\documentclass[12pt,twoside,reqno]{amsart}
\usepackage[colorlinks=true,citecolor=blue]{hyperref}
\usepackage{mathptmx, amsmath, amssymb, amsfonts, amsthm, enumerate, color}
\usepackage{graphicx}
\usepackage{epstopdf}

\newtheorem{theorem}{Theorem}[section]
\newtheorem{corollary}{Corollary}[section]
\newtheorem{lemma}{Lemma}[section]

\theoremstyle{definition}

\newtheorem{remark}{Remark}[section]

\numberwithin{equation}{section}
\newcommand{\D}{\mathbb{D}}
\newcommand{\Z}{\mathcal{Z}}
\newcommand{\B}{\mathcal{B}}
\renewcommand{\H}{\mathcal{H}}
\newcommand{\Dir}{\mathcal{D}}

\begin{document}
\setcounter{page}{1}

\vspace*{1.0cm}
\title[Exact Norms of Generalized Hilbert Matrix Operators into Analytic Zygmund-Type Spaces]
{Exact Norms of Generalized Hilbert Matrix Operators into Analytic Zygmund-Type Spaces}
\author[ C. Su, S. Ye]{Chaofan Su, Shanli Ye$^{*}$}
\maketitle
\vspace*{-0.6cm}

\begin{center}
{\footnotesize {\it

(School of Science, Zhejiang University of Science and Technology, Hangzhou 310023, China.)

}}\end{center}
\begin{abstract}
We investigate the operator norms of generalized Hilbert matrix operators induced by positive Borel measures on the interval $[0,1)$ into analytic Zygmund-type spaces. Let $\alpha>0$. Under appropriate Carleson-type conditions, we obtain the exact operator norm
$
\|\mathcal{H}_\mu\|_{\mathcal{Z}\to\mathcal{Z}_\alpha}=\mu_0+\mu_1+A_{\mu,\alpha}.
$
As an application, we obtain the exact norm of the classical Hilbert operator when $\alpha=2$,
$\|\mathcal{H}\|_{\mathcal{Z}\to\mathcal{Z}_2}=\frac{11}{2}$.
In addition, using sharp pointwise estimates together with the reproducing-kernel Hilbert-space structure of the Dirichlet space,
we derive exact norm formulas for
$\H_\mu:\B\to\Z_\alpha$ and $\H_\mu:\Dir\to\Z_\alpha$;
in the Dirichlet-space case, we also obtain the exact essential norm and
corresponding compactness criteria.\\
{\small\bf Keywords}\quad {Generalized Hilbert matrix operator; operator norm; Zygmund space; Bloch space; Dirichlet space; Carleson measure}

\end{abstract}

\renewcommand{\thefootnote}{}
\footnotetext{ $^*$Corresponding author.
\par
E-mail addresses:  slye@zust.edu.cn (S. Ye).
\par
}

\section{Introduction}

The Hilbert matrix operator, though originating from a classical infinite matrix, exhibits surprisingly rich behavior when viewed as an operator on spaces of analytic functions. Its boundedness and norm depend delicately on the geometry of the underlying function spaces. Over the past decades, the Hilbert matrix operator has been studied on a wide range of analytic function spaces from the viewpoints of boundedness, compactness, operator norms, and essential norms; see, for example, \cite{DiamantopoulosSiskakis2000,LanuchaNowakPavlovic2012}. Particular attention has been paid to exact norm problems. Bo\v{z}in and Karapetrovi\'c \cite{BozinKarapetrovic2018} determined the norm of the Hilbert matrix on Bergman spaces, while Karapetrovi\'c \cite{Karapetrovic2018} considered the corresponding problem on weighted Bergman spaces. More recently,  Wulan et al. \cite{Wu} provided further interesting results. On the other hand, exact norm problems between several spaces of analytic functions have continued to attract attention. Hu and Ye \cite{HuYe2025} obtained exact norm results between several spaces of analytic functions, and Bellavita and Stylogiannis \cite{BellavitaStylogiannis2025} studied the Hilbert matrix operator between conformally invariant spaces, including norm problems involving bounded analytic functions and Dirichlet-type spaces.

A natural extension of the classical Hilbert matrix is obtained by using the moments of a positive Borel measure on $[0,1)$. The resulting generalized Hilbert matrix operators form a flexible class that contains the classical Hilbert operator as the special case where $d\mu(t)=dt$ and connects infinite-matrix problems with analytic integral operators induced by measures. Generalized Hilbert operators have been studied on a variety of classical analytic function spaces. Chatzifountas, Girela, and Pel\'aez \cite{ChatzifountasGirelaPelaez2014} investigated generalized Hilbert matrices acting on Hardy spaces, while Galanopoulos, Girela, Pel\'aez, and Siskakis \cite{GalanopoulosGirelaPelaezSiskakis2014} developed a systematic study of generalized Hilbert operators. Related operators induced by radial measures on the Dirichlet space were considered by Galanopoulos et al. \cite{GalanopoulosGirelaMasMerchan2023}. In another direction, measure-induced operators on weighted spaces of holomorphic functions with sup-norms have recently been studied by Beltr\'an-Meneu, Bonet, and Jord\'a. In \cite{BeltranMeneuBonetJorda2024}, they considered Ces\`aro operators associated with Borel measures, and in \cite{BeltranMeneuBonetJorda2025} they investigated boundedness, compactness, and related properties of generalized Hilbert operators on such weighted spaces.

Besides boundedness and compactness, the determination of exact operator
norms and essential norms is substantially more delicate, since one needs
not only an upper estimate but also a mechanism producing a matching lower
estimate. Lindstr\"om, Miihkinen, and Norrbo
\cite{LindstromMiihkinenNorrbo2022}, together with the subsequent
corrigendum \cite{LindstromMiihkinenNorrboCorrigendum2024}, studied exact
essential norms of generalized Hilbert matrix operators on classical
analytic function spaces. Essential-norm problems for operators taking
values in Zygmund-type spaces have also been considered in related
settings; see, for example,
\cite{EsmaeiliLindstrom2013,Bakhit2022}.

Zygmund-type spaces provide a natural setting for such questions because
their norms involve the growth of the second derivative, leading to a
different interaction with the kernel of a generalized Hilbert operator.
Manavi and Hassanlou \cite{ManaviHassanlou2022} studied boundedness and
compactness of generalized Hilbert matrices induced by positive Borel
measures on Zygmund-type spaces, while Guo and Tang \cite{GuoTang2025}
obtained norm estimates for the classical Hilbert operator in a setting
involving spaces of bounded analytic functions and Zygmund-type spaces.
Nevertheless, exact operator-norm formulas for generalized Hilbert
operators with values in weighted analytic Zygmund-type spaces appear to
be much less developed. This provides the main motivation for the present
work.

Motivated by the above works, we investigate exact norm problems for
generalized Hilbert operators induced by positive Borel measures from
three classical analytic function spaces into weighted analytic
Zygmund-type spaces. More precisely, for $\alpha>0$, we consider
\[
\H_\mu:\Z\longrightarrow\Z_\alpha,\qquad
\H_\mu:\B\longrightarrow\Z_\alpha,
\qquad\text{and}\qquad
\H_\mu:\Dir\longrightarrow\Z_\alpha.
\]
The three domain spaces have substantially different norm and growth
structures, and consequently the sharp norm estimates require different
arguments. In the Dirichlet-space case, the Hilbert-space structure also
allows us to determine the exact essential norm and the corresponding
compactness criteria. The Carleson-type assumptions imposed below are
used as sufficient conditions ensuring that the operators are well-defined
and bounded and that the quantities occurring in the norm
formulas are finite; we do not aim to characterize boundedness by
necessary and sufficient conditions.

Our main results are the following. Under appropriate Carleson-type
assumptions on the inducing measure $\mu$,
\[
\|\H_\mu\|_{\Z\to\Z_\alpha}
=\mu_0+\mu_1+A_{\mu,\alpha},
\]
where $A_{\mu,\alpha}$ is defined in (2.6).

 For the Bloch space, with an auxiliary measure $\lambda$ given by
\[
d\lambda(t)=\frac12\log\frac{1+t}{1-t}\,d\mu(t),
\]
we obtain
\[
\|\H_\mu\|_{\B\to\Z_\alpha}
=\max\big\{
\mu_0+\mu_1+A_{\mu,\alpha},
\lambda_0+\lambda_1+A_{\lambda,\alpha}
\big\}.
\]
For the Dirichlet space, the exact norm is expressed in terms of the reproducing kernel as
\[
\|\H_\mu\|_{\Dir\to\Z_\alpha}
=\sup_{0\le r<1}
\left(
\int_{[0,1)}\int_{[0,1)}
Q_r(t)Q_r(s)\log\frac{e}{1-ts}\,
d\mu(t)d\mu(s)
\right)^{1/2},
\]
where $Q_r$ is defined in Theorem 3.3 below.

We further determine the exact essential norm in the Dirichlet-space case. For
\[
\gamma_n(r)
:=
2(1-r^2)^\alpha
\int_{[0,1)}
\frac{t^{n+2}}{(1-rt)^3}\,d\mu(t),
\qquad n\ge0,
\]
we prove that
\[
\|\H_\mu\|_{e,\Dir\to\Z_\alpha}
=
\limsup_{r\to1^-}
\left(
\gamma_0(r)^2+
\sum_{n=1}^{\infty}\frac{\gamma_n(r)^2}{n}
\right)^{1/2}.
\]
As a concrete application of the first norm formula, when $\mu$ is the
Lebesgue measure and $\alpha=2$, the classical Hilbert operator satisfies
\[
\|\H\|_{\Z\to\Z_2}=\frac{11}{2}.
\]
In the Dirichlet-space case, the essential-norm formula further yields an
exact compactness criterion; in particular, under the stated assumptions,
$\H_\mu:\Dir\to\Z_\alpha$ is compact whenever $\alpha\ge3$.

The sharpness mechanisms behind these formulas reflect the different
structures of the three domain spaces. For $\Z\to\Z_\alpha$, the sharp
pointwise control of Zygmund functions, together with the positivity of
the inducing measure, allows the constant function $f\equiv1$ to attain
simultaneously the zeroth-order, first-order, and second-derivative
contributions to the target norm. In the Bloch-space case, the logarithmic
growth of Bloch functions is incorporated into the auxiliary measure
$\lambda$, and the two terms in the resulting max-type formula are attained
by the constant function and the extremal function
\[
\frac12\log\frac{1+z}{1-z},
\]
respectively. For the Dirichlet space, the pointwise growth estimate
ensures the finiteness of the relevant integral expressions, while the
exact norm is obtained by exploiting the reproducing-kernel Hilbert-space
structure: the components of the $\Z_\alpha$-norm are combined through
unimodular parameters and reduced to the norm of a linear functional on
$\Dir$, to which Parseval's identity applies. The same Hilbert-space
framework, after removing the finite-rank zeroth- and first-order
contributions, reduces the essential norm to the high-order tail of the
Dirichlet basis expansion and leads to the boundary $\limsup$ formula
above.

The paper is organized as follows. Section 2 collects the preliminaries on
generalized Hilbert operators, the function spaces under consideration,
and the relevant Carleson-type conditions. Section 3 establishes the exact
operator norms from $\Z$, $\B$, and $\Dir$ into $\Z_\alpha$, including the
explicit computation for the classical Hilbert operator at $\alpha=2$,
and then treats the exact essential norm and compactness in the
Dirichlet-space case.

\section{Preliminaries}

\subsection{Generalized Hilbert operators}

Let $\mu$ be a positive Borel measure on $[0,1)$ and set
\[
\mu_n:=\int_{[0,1)}t^n\,d\mu(t),\qquad n\ge0.
\]
The generalized Hilbert matrix generated by the moment sequence
$\{\mu_n\}_{n\ge0}$ is
\[
\H_\mu:=(\mu_{n+k})_{n,k\ge0}.
\]

Whenever $f|_{[0,1)}\in L^1(\mu)$, we consider the generalized
Hilbert operator through the integral representation
\begin{equation}
\H_\mu f(z)
=
\int_{[0,1)}
\frac{f(t)}{1-tz}\,d\mu(t),
\qquad z\in\D.
\tag{2.1}
\end{equation}
For polynomials
\[
f(z)=\sum_{k=0}^{N}a_kz^k,
\]
this representation agrees with the generalized Hilbert matrix
$(\mu_{n+k})_{n,k\ge0}$.

\subsection{Function spaces and Carleson measures}

Let $H(\D)$ denote the space of holomorphic functions on $\D$. Area measure is normalized by $dA(z)=\pi^{-1}dx\,dy$.

For $\alpha>0$, the \emph{weighted analytic Zygmund space} $\Z_\alpha$ consists of all $f\in H(\D)$ such that
\begin{equation}
\|f\|_{\Z_\alpha}:=|f(0)|+|f'(0)|+\sup_{z\in\D}(1-|z|^2)^\alpha|f''(z)|<\infty.
\tag{2.2}
\end{equation}
When $\alpha=1$, we write $\Z_1=\Z$, the classical Zygmund space. Basic properties of Zygmund-type spaces can be found in \cite{EsmaeiliLindstrom2013,LiStevic2007}.

The \emph{Bloch space} $\B$ is defined by
\begin{equation}
\|f\|_{\B}:=|f(0)|+\sup_{z\in\D}(1-|z|^2)|f'(z)|<\infty.
\tag{2.3}
\end{equation}
We denote the corresponding Bloch seminorm by
\[
\|f\|_{\B,*}:=\sup_{z\in\D}(1-|z|^2)|f'(z)|.
\]
For classical properties of the Bloch space, see \cite{AndersonCluniePommerenke1974,Zhu1993}.

The \emph{Dirichlet space} $\Dir$ is defined by the Hilbert norm
\begin{equation}
\|f\|_{\Dir}^2:=|f(0)|^2+\int_\D |f'(z)|^2\,dA(z)<\infty.
\tag{2.4}
\end{equation}
This normalization gives $\|1\|_\Dir=1$. For the Dirichlet space and its reproducing kernels, see \cite{ElFallahKellayMashreghiRansford2014}; for measure-induced operators on $\Dir$, see \cite{GalanopoulosGirelaMasMerchan2023}.

Let $s>0$. A positive Borel measure $\sigma$ on $[0,1)$ is called an \emph{$s$-Carleson measure} if
\begin{equation}
\sup_{0\le a<1}\frac{\sigma([a,1))}{(1-a)^s}<\infty.
\tag{2.5}
\end{equation}
Taking $a=0$ shows that every such measure is finite. For finite $\sigma$, its moments are $\sigma_n=\int_{[0,1)} t^n d\sigma(t)$; in particular $\sigma_0=\sigma([0,1))$ and $\sigma_1=\int_{[0,1)} t\,d\sigma(t)$.

We shall frequently use the quantity
\begin{equation}
A_{\sigma,\alpha}:=2\sup_{0\le r<1}(1-r^2)^\alpha
\int_{[0,1)}\frac{t^2}{(1-rt)^3}\,d\sigma(t).
\tag{2.6}
\end{equation}
This is the third-order kernel that arises naturally in estimating the second derivative of $\H_\mu f$.

\subsection{Auxiliary estimates}

We collect here several standard estimates needed in the proofs of the main theorems.

\begin{remark}[cf. \cite{YeHu2012}]
For every $f\in\Z$, one has $\|f\|_\infty:=\sup_{\D}|f|\le\|f\|_\Z$. In \cite{YeHu2012}, the seminorm and full norm are denoted differently; our $\|\cdot\|_\Z$ coincides with the full norm $\|\cdot\|_*$ of that paper, so the estimate holds with constant $1$.
\end{remark}

\begin{lemma}
Let $\alpha>0$ and let $\sigma$ be a positive Borel measure on $[0,1)$. If $0<\alpha<3$ and $\sigma$ is a $(3-\alpha)$-Carleson measure, then $A_{\sigma,\alpha}<\infty$. If $\alpha\ge3$ and $\sigma$ is finite, then again $A_{\sigma,\alpha}<\infty$.
\end{lemma}
\begin{proof}
For $0<\alpha<3$, the kernel-integral criterion for Carleson measures \cite[Theorem 10]{BeltranMeneuBonetJorda2024} gives
\[
K_{\sigma,\alpha}:=\sup_{0\le r<1}(1-r)^\alpha\int_{[0,1)}\frac{1}{(1-rt)^3}\,d\sigma(t)<\infty.
\]
Since $t^2\le1$ and $1-r^2\le2(1-r)$, we get $A_{\sigma,\alpha}\le2^{\alpha+1}K_{\sigma,\alpha}<\infty$.

For $\alpha\ge3$, using $(1-r^2)/(1-rt)\le2$ and $(1-r^2)^{\alpha-3}\le1$, we obtain
\[
A_{\sigma,\alpha}
\le 2\sup_{0\le r<1}\int_{[0,1)}t^2\frac{(1-r^2)^3}{(1-rt)^3}\,d\sigma(t)
\le 16\int_{[0,1)}t^2\,d\sigma(t)\le16\sigma_0<\infty.
\qedhere
\]
\end{proof}

\begin{lemma}[cf. \cite{ElFallahKellayMashreghiRansford2014}]
If $f\in\Dir$, then for every $z\in\D$,
\[
|f(z)|\le \Psi(z)\|f\|_\Dir,\qquad
\Psi(z):=\left(\log\frac{e}{1-|z|^2}\right)^{1/2}.
\tag{2.7}
\]
\end{lemma}
\begin{proof}
Under the norm (2.4), the reproducing kernel of $\Dir$ at $z$ is $K_z(w)=1+\log(1/(1-\bar z w))$. Hence $|f(z)|\le\|f\|_\Dir\|K_z\|_\Dir$, and $\|K_z\|_\Dir^2=K_z(z)=\log(e/(1-|z|^2))$.
\end{proof}

\begin{lemma}
Let $\mu$ be finite and $f\in L^1(\mu)$. Define
\[
Tf(z):=\int_{[0,1)}\frac{f(t)}{1-tz}\,d\mu(t),\qquad z\in\D.
\]
Then $Tf\in H(\D)$, and for all $z\in\D$,
\begin{equation}
(Tf)'(z)=\int_{[0,1)}\frac{t f(t)}{(1-tz)^2}\,d\mu(t),\qquad
(Tf)''(z)=2\int_{[0,1)}\frac{t^2 f(t)}{(1-tz)^3}\,d\mu(t).
\tag{2.8}
\end{equation}
\end{lemma}
\begin{proof}
For $|z|\le R<1$, the integrands are dominated by integrable multiples of $|f(t)|$; differentiation under the integral sign is justified by dominated convergence.
\end{proof}
\begin{remark}
For a bounded operator $T:X\to Y$ between Banach spaces, recall that its essential norm is
\[
\|T\|_e:=\inf\{\|T-K\|:K:X\to Y\text{ is compact}\}.
\]
\end{remark}
The following result is a direct adaptation of
\cite[Proposition~5.1]{Shapiro1987} to the setting of bounded operators
from the Dirichlet space into an arbitrary Banach space.
\begin{lemma}
Let $X$ be a Banach space and let $T:\Dir\to X$ be bounded. If
\[
f(z)=a_0+\sum_{n=1}^\infty a_nz^n\in\Dir,
\]
define
\[
P_Nf(z):=\sum_{n=0}^N a_nz^n,\qquad Q_N:=I-P_N.
\]
Then
\[
\|T\|_e=\lim_{N\to\infty}\|TQ_N\|.
\]
\end{lemma}
\begin{proof}
Since $P_N$ is the orthogonal projection of $\Dir$ onto $\operatorname{span}\{1,z,\ldots,z^N\}$, $TP_N$ has finite rank and $\|Q_N\|\le1$. Hence
\[
\|T\|_e\le \|T-TP_N\|=\|TQ_N\|.
\]
Moreover, $\|TQ_N\|$ is decreasing in $N$, so its limit exists.

Let $K:\Dir\to X$ be compact. We claim that $\|KQ_N\|\to0$. Otherwise, there exist $\varepsilon>0$, integers $N_j\to\infty$, and $f_j\in\Dir$ with $\|f_j\|_\Dir\le1$ such that
\[
\|KQ_{N_j}f_j\|\ge\varepsilon.
\]
Set $g_j=Q_{N_j}f_j$. For every $h\in\Dir$, since $Q_{N_j}$ is self-adjoint,
\[
|\langle g_j,h\rangle_\Dir|
=|\langle f_j,Q_{N_j}h\rangle_\Dir|
\le\|Q_{N_j}h\|_\Dir\longrightarrow0.
\]
Thus $g_j\rightharpoonup0$ in $\Dir$. Compactness of $K$ then gives $\|Kg_j\|\to0$, a contradiction. Therefore $\|KQ_N\|\to0$. Consequently,
\[
\|TQ_N\|\le\|(T-K)Q_N\|+\|KQ_N\|
\le\|T-K\|+\|KQ_N\|.
\]
Letting $N\to\infty$ and then taking the infimum over all compact $K$ yields
\[
\lim_{N\to\infty}\|TQ_N\|\le\|T\|_e.
\]
The reverse inequality was proved above.
\end{proof}

\section{Exact Norms for Generalized Hilbert Matrix Operators}

\subsection{Exact norm from $\Z$ to $\Z_\alpha$}

\begin{theorem}
Let $\alpha>0$ and let $\mu$ be a positive Borel measure on $[0,1)$ satisfying
\[
\begin{cases}
\mu\text{ is a }(3-\alpha)\text{-Carleson measure},&0<\alpha<3,\\
\mu\text{ is a finite positive Borel measure},&\alpha\ge3.
\end{cases}
\]
Then $\H_\mu:\Z\to\Z_\alpha$ is bounded and
\begin{equation}
\|\H_\mu\|_{\Z\to\Z_\alpha}=\mu_0+\mu_1+A_{\mu,\alpha}.
\tag{3.1}
\end{equation}
\end{theorem}
\begin{proof}
By hypothesis and Lemma 2.1, $\mu$ is finite and $A_{\mu,\alpha}<\infty$. For $f\in\Z$, Remark 2.1 gives $\|f\|_\infty\le\|f\|_\Z$, so $f|_{[0,1)}\in L^1(\mu)$; the integral representation of $\H_\mu f$ is well-defined and differentiation under the integral sign is justified by Lemma 2.3.

At $z=0$,
\[
|(\H_\mu f)(0)|\le\mu_0\|f\|_\Z,\qquad |(\H_\mu f)'(0)|\le\mu_1\|f\|_\Z.
\]
For $z\in\D$, let $r=|z|$. Using $|1-tz|\ge1-tr$ and (2.8),
\[
(1-|z|^2)^\alpha|(\H_\mu f)''(z)|
\le2\|f\|_\infty(1-r^2)^\alpha\int_{[0,1)}\frac{t^2}{(1-tr)^3}\,d\mu(t)
\le A_{\mu,\alpha}\|f\|_\Z.
\]
Thus $\|\H_\mu f\|_{\Z_\alpha}\le(\mu_0+\mu_1+A_{\mu,\alpha})\|f\|_\Z$, giving the upper bound.

For the reverse inequality, take $f_0\equiv1$. Then $\|f_0\|_\Z=1$, and by Lemma 2.3,
\[
(\H_\mu f_0)(0)=\mu_0,\qquad (\H_\mu f_0)'(0)=\mu_1,
\]
\[
(\H_\mu f_0)''(z)=2\int_{[0,1)}\frac{t^2}{(1-tz)^3}\,d\mu(t).
\]
For $z=r\in[0,1)$, the integrand is nonnegative, and hence
\[
\sup_{z\in\D}(1-|z|^2)^\alpha|(\H_\mu f_0)''(z)|
\ge
2\sup_{0\le r<1}(1-r^2)^\alpha
\int_{[0,1)}\frac{t^2}{(1-rt)^3}\,d\mu(t)
=A_{\mu,\alpha}.
\]
On the other hand, the upper estimate proved above, applied to $f_0$, gives the reverse inequality. Therefore
\[
\sup_{z\in\D}(1-|z|^2)^\alpha|(\H_\mu f_0)''(z)|=A_{\mu,\alpha}.
\]
Hence $\|\H_\mu f_0\|_{\Z_\alpha}=\mu_0+\mu_1+A_{\mu,\alpha}$, yielding the lower bound.
\end{proof}

\begin{corollary}
If $\mu$ is a $2$-Carleson measure, then $\H_\mu:\Z\to\Z$ is bounded and
\[
\|\H_\mu\|_{\Z\to\Z}=\mu_0+\mu_1+A_\mu,
\]
where $A_\mu:=2\sup_{0\le r<1}(1-r^2)\int_{[0,1)}t^2(1-rt)^{-3}d\mu(t)$.
\end{corollary}

\begin{corollary}
Let $\alpha\ge2$. The classical Hilbert operator
\[
\H f(z)=\int_0^1\frac{f(t)}{1-tz}\,dt
\]
is bounded from $\Z$ to $\Z_\alpha$, and
\[
\|\H\|_{\Z\to\Z_\alpha}
=\frac32+A_\alpha,
\]
where
\[
A_\alpha
:=2\sup_{0\le r<1}(1-r^2)^\alpha
\int_0^1\frac{t^2}{(1-rt)^3}\,dt.
\]
In particular,
\[
\|\H\|_{\Z\to\Z_2}=\frac{11}{2}.
\]
\end{corollary}

\begin{proof}
Let $m$ be the Lebesgue measure on $[0,1)$. For
$2\le\alpha<3$,
\[
\frac{m([a,1))}{(1-a)^{3-\alpha}}
=(1-a)^{\alpha-2}\le1,
\]
so $m$ is a $(3-\alpha)$-Carleson measure, while for
$\alpha\ge3$ it is finite. Hence Theorem~3.1 applies and, since
$m_0=1$ and $m_1=1/2$,
\[
\|\H\|_{\Z\to\Z_\alpha}
=\frac32+A_\alpha.
\]

For $\alpha=2$, set
\[
F(r):=
2(1-r^2)^2\int_0^1\frac{t^2}{(1-rt)^3}\,dt.
\]
The change of variables
\[
x=\frac{1-t}{1-rt}
\]
gives
\[
F(r)=2(1+r)^2
\int_0^1\frac{(1-x)^2}{1-rx}\,dx.
\]
Thus $F$ is increasing on $[0,1)$, and by monotone convergence,
\[
A_2
=\lim_{r\to1^-}F(r)
=8\int_0^1(1-x)\,dx
=4.
\]
Therefore
\[
\|\H\|_{\Z\to\Z_2}
=\frac32+4
=\frac{11}{2}.
\]
\end{proof}

\subsection{Exact norm from the Bloch space to $\Z_\alpha$}

\begin{theorem}
Let $\alpha>0$ and let $\mu$ be a positive Borel measure on $[0,1)$. Define
\[
L(t):=\frac12\log\frac{1+t}{1-t},\qquad0\le t<1,
\]
and define measures $\lambda$ and $\nu_B$ by
\[
d\lambda(t)=L(t)\,d\mu(t),\qquad d\nu_B(t)=(1+L(t))\,d\mu(t).
\]
If
\[
\begin{cases}
\nu_B\text{ is a }(3-\alpha)\text{-Carleson measure},&0<\alpha<3,\\
\nu_B\text{ is a finite positive Borel measure},&\alpha\ge3,
\end{cases}
\]
then $\H_\mu:\B\to\Z_\alpha$ is bounded and
\begin{equation}
\|\H_\mu\|_{\B\to\Z_\alpha}
=\max\{\mu_0+\mu_1+A_{\mu,\alpha},\;\lambda_0+\lambda_1+A_{\lambda,\alpha}\}.
\tag{3.2}
\end{equation}
\end{theorem}
\begin{proof}
Since $\nu_B=\mu+\lambda$, both $\mu$ and $\lambda$ satisfy the Carleson/finiteness condition; hence $A_{\mu,\alpha},A_{\lambda,\alpha}<\infty$ by Lemma 2.1.

Take $f\in\B$ and write $g=f-f(0)$. Then $g(0)=0$ and $\|f\|_\B=|f(0)|+\|g\|_{\B,*}$. For $0\le t<1$,
\[
|g(t)|\le\int_0^t|g'(s)|ds\le\|g\|_{\B,*}\int_0^t\frac{ds}{1-s^2}=L(t)\|g\|_{\B,*}.
\]
Thus $\int_{[0,1)}|g|\,d\mu\le\lambda_0\|g\|_{\B,*}<\infty$, so $\H_\mu g$ is well-defined.

By linearity, $\H_\mu f=f(0)\H_\mu1+\H_\mu g$. The constant-function calculation from Theorem 3.1 gives
\[
\|\H_\mu1\|_{\Z_\alpha}=\mu_0+\mu_1+A_{\mu,\alpha}.
\]
For $\H_\mu g$, using $|g(t)|\le L(t)\|g\|_{\B,*}$,
\[
|(\H_\mu g)(0)|\le\lambda_0\|g\|_{\B,*},\qquad
|(\H_\mu g)'(0)|\le\lambda_1\|g\|_{\B,*},
\]
and for $z\in\D$ with $r=|z|$,
\[
(1-r^2)^\alpha|(\H_\mu g)''(z)|
\le2(1-r^2)^\alpha\int_{[0,1)}\frac{t^2L(t)}{(1-tr)^3}\,d\mu(t)\|g\|_{\B,*}
\le A_{\lambda,\alpha}\|g\|_{\B,*}.
\]
Therefore
\[
\|\H_\mu g\|_{\Z_\alpha}\le(\lambda_0+\lambda_1+A_{\lambda,\alpha})\|g\|_{\B,*}.
\]
Combining the estimates yields the upper bound.

For the lower bound, the constant function $f_0\equiv1$ gives $\mu_0+\mu_1+A_{\mu,\alpha}$. The extremal Bloch function
\[
f_1(z):=\frac12\log\frac{1+z}{1-z}
\]
satisfies $\|f_1\|_\B=1$, $f_1(t)=L(t)$, and hence $\H_\mu f_1=\H_\lambda1$. Thus
\[
\|\H_\mu f_1\|_{\Z_\alpha}=\|\H_\lambda1\|_{\Z_\alpha}
=\lambda_0+\lambda_1+A_{\lambda,\alpha}.
\]
This proves the reverse inequality.
\end{proof}

\subsection{Exact norm from the Dirichlet space to $\Z_\alpha$}

\begin{remark}
Unlike the Bloch-space case, the Dirichlet space carries a Hilbert norm, so separation of the constant part does not directly yield a max-type formula. Instead, we use the reproducing-kernel Hilbert-space structure of $\Dir$. The following theorem gives the exact norm in terms of the Dirichlet reproducing kernel.
\end{remark}

\begin{theorem}
Let $\alpha>0$, let $\mu$ be a positive Borel measure on $[0,1)$, and define
\[
d\nu_D(t):=\Psi(t)\,d\mu(t),\qquad \Psi(t):=\left(\log\frac{e}{1-t^2}\right)^{1/2}.
\]
For $0\le r,t<1$, set
\[
Q_r(t):=1+t+\frac{2(1-r^2)^\alpha t^2}{(1-rt)^3},
\]
and for $n\ge0$ define
\[
\beta_n(r):=\int_{[0,1)}t^nQ_r(t)\,d\mu(t),\qquad0\le r<1.
\]
If
\[
\begin{cases}
\nu_D\text{ is a }(3-\alpha)\text{-Carleson measure},&0<\alpha<3,\\
\nu_D\text{ is a finite positive Borel measure},&\alpha\ge3,
\end{cases}
\]
then $\H_\mu:\Dir\to\Z_\alpha$ is bounded and
\begin{equation}
\|\H_\mu\|_{\Dir\to\Z_\alpha}
=\sup_{0\le r<1}\left(\beta_0(r)^2+\sum_{n=1}^\infty\frac{\beta_n(r)^2}{n}\right)^{1/2}.
\tag{3.3}
\end{equation}
Equivalently,
\begin{equation}
\|\H_\mu\|_{\Dir\to\Z_\alpha}
=\sup_{0\le r<1}\left(\int_{[0,1)}\int_{[0,1)}Q_r(t)Q_r(s)\log\frac{e}{1-ts}\,d\mu(t)d\mu(s)\right)^{1/2}.
\tag{3.4}
\end{equation}
\end{theorem}
\begin{proof}
By hypothesis and Lemma 2.1, $(\nu_D)_0<\infty$ and $A_{\nu_D,\alpha}<\infty$. Since $\Psi\ge1$, $\mu$ is finite. For $f\in\Dir$, Lemma 2.2 gives
\[
\int_{[0,1)}|f(t)|\,d\mu(t)\le(\nu_D)_0\|f\|_\Dir<\infty,
\]
so $\H_\mu f$ is well-defined.

Define linear functionals on $\Dir$:
\[
\Lambda_0(f):=(\H_\mu f)(0),\quad
\Lambda_1(f):=(\H_\mu f)'(0),\quad
\Lambda_z(f):=(1-|z|^2)^\alpha(\H_\mu f)''(z).
\]
Then
\[
\|\H_\mu f\|_{\Z_\alpha}=|\Lambda_0(f)|+|\Lambda_1(f)|+\sup_{z\in\D}|\Lambda_z(f)|.
\]
Using
\[
|a|+|b|+|c|=\sup_{|\eta_0|=|\eta_1|=|\eta_2|=1}|\eta_0a+\eta_1b+\eta_2c|,
\]
we obtain
\begin{equation}
\|\H_\mu\|_{\Dir\to\Z_\alpha}
=\sup_{z\in\D}\sup_{|\eta_i|=1}\|\Lambda_{z,\eta}\|_{\Dir^*},
\tag{3.5}
\end{equation}
where $\Lambda_{z,\eta}:=\eta_0\Lambda_0+\eta_1\Lambda_1+\eta_2\Lambda_z$.

For $r=|z|$,
\[
\Lambda_{z,\eta}(f)=\int_{[0,1)}q_{z,\eta}(t)f(t)\,d\mu(t),
\quad
q_{z,\eta}(t)=\eta_0+\eta_1t+\frac{2\eta_2(1-r^2)^\alpha t^2}{(1-tz)^3}.
\]
Since $|q_{z,\eta}(t)|\le Q_r(t)$, Lemma 2.2 gives
\[
|\Lambda_{z,\eta}(f)|\le\|f\|_\Dir\int_{[0,1)}Q_r(t)\,d\nu_D(t),
\]
so $\Lambda_{z,\eta}\in\Dir^*$.

Let
\[
c_n(z,\eta):=\int_{[0,1)}t^nq_{z,\eta}(t)\,d\mu(t),\qquad n\ge0.
\]
Since $\{1,w,w^2/\sqrt2,w^3/\sqrt3,\ldots\}$ is an orthonormal basis of $\Dir$, the Riesz representation theorem together with Parseval's identity gives
\[
\|\Lambda_{z,\eta}\|_{\Dir^*}^2
=|c_0(z,\eta)|^2+\sum_{n=1}^\infty\frac{|c_n(z,\eta)|^2}{n}.
\]
As $|c_n(z,\eta)|\le\beta_n(r)$, we obtain
\[
\|\H_\mu\|_{\Dir\to\Z_\alpha}
\le\sup_{0\le r<1}\left(\beta_0(r)^2+\sum_{n=1}^\infty\frac{\beta_n(r)^2}{n}\right)^{1/2}.
\]

For the reverse inequality, fix $r$ and take $z=r$, $\eta_0=\eta_1=\eta_2=1$. Then $q_{r,\eta}=Q_r$ and $c_n(r,\eta)=\beta_n(r)$, so
\[
\|\Lambda_{r,\eta}\|_{\D^*}
=\left(\beta_0(r)^2+\sum_{n=1}^\infty\frac{\beta_n(r)^2}{n}\right)^{1/2}.
\]
Taking the supremum over $r$ and using (3.5) yields the lower bound.

Finally, by Tonelli's theorem,
\[
\beta_0(r)^2+\sum_{n=1}^\infty\frac{\beta_n(r)^2}{n}
=\int_{[0,1)}\int_{[0,1)}Q_r(t)Q_r(s)\log\frac{e}{1-ts}\,d\mu(t)d\mu(s),
\]
which proves (3.4). The finiteness follows from the Cauchy--Schwarz inequality for the Dirichlet reproducing kernel:
\[
\log\frac{e}{1-ts}\le\Psi(t)\Psi(s),
\]
which gives the bound $((\nu_D)_0+(\nu_D)_1+A_{\nu_D,\alpha})^2$.
\end{proof}
\subsection{Exact essential norm from the Dirichlet space to $\Z_\alpha$}
\begin{theorem}
Let $\alpha>0$ and let $\mu$ be a positive Borel measure on $[0,1)$. Define
\[
d\nu_D(t):=\Psi(t)\,d\mu(t),\qquad
\Psi(t):=\left(\log\frac{e}{1-t^2}\right)^{1/2},
\]
and assume
\[
\begin{cases}
\nu_D\text{ is a }(3-\alpha)\text{-Carleson measure},&0<\alpha<3,\\
\nu_D\text{ is a finite positive Borel measure},&\alpha\ge3.
\end{cases}
\]
For $n\ge0$ and $0\le r<1$, set
\[
\gamma_n(r):=2(1-r^2)^\alpha
\int_{[0,1)}\frac{t^{n+2}}{(1-rt)^3}\,d\mu(t).
\]
Then
\begin{equation}
\|\H_\mu\|_{e,\Dir\to\Z_\alpha}
=\limsup_{r\to1^-}
\left(\gamma_0(r)^2+\sum_{n=1}^\infty\frac{\gamma_n(r)^2}{n}\right)^{1/2}.
\tag{3.6}
\end{equation}
Equivalently,
\begin{equation}
\begin{split}
\|\H_\mu\|_{e,\Dir\to\Z_\alpha}
=2\limsup_{r\to1^-}(1-r^2)^\alpha
\Bigg(&\int_{[0,1)}\int_{[0,1)}
\frac{t^2s^2}{(1-rt)^3(1-rs)^3}\\
&\times\log\frac{e}{1-ts}\,d\mu(t)d\mu(s)\Bigg)^{1/2}.
\end{split}
\tag{3.7}
\end{equation}
\end{theorem}
\begin{proof}
By Theorem 3.3, $\H_\mu:\Dir\to\Z_\alpha$ is bounded. Define
\[
\Pi g(z):=g(0)+g'(0)z,\qquad g\in\Z_\alpha,
\]
and set
\[
S:=(I-\Pi)\H_\mu.
\]
The operator $\Pi\H_\mu$ has finite rank, and hence
\[
\|\H_\mu\|_{e,\Dir\to\Z_\alpha}=\|S\|_e.
\]
Moreover, $(Sf)(0)=(Sf)'(0)=0$ and $(Sf)''=(\H_\mu f)''$, so
\[
\|Sf\|_{\Z_\alpha}
=\sup_{z\in\D}(1-|z|^2)^\alpha|(\H_\mu f)''(z)|.
\]
For $z\in\D$, define
\[
\Gamma_z(f):=2(1-|z|^2)^\alpha
\int_{[0,1)}\frac{t^2f(t)}{(1-tz)^3}\,d\mu(t).
\]
Then, by Lemma 2.3,
\[
\Gamma_z(f)=(1-|z|^2)^\alpha(\H_\mu f)''(z).
\]
Applying Lemma 2.4 to $S$ gives
\[
\|\H_\mu\|_{e,\Dir\to\Z_\alpha}
=\lim_{N\to\infty}\|SQ_N\|,
\qquad
\|SQ_N\|=\sup_{z\in\D}\|\Gamma_zQ_N\|_{\Dir^*}.
\]

For $n\ge0$, write
\[
c_n(z):=2(1-|z|^2)^\alpha
\int_{[0,1)}\frac{t^{n+2}}{(1-tz)^3}\,d\mu(t).
\]
Since $\{1,w,w^2/\sqrt2,w^3/\sqrt3,\ldots\}$ is an orthonormal basis of $\Dir$,
the Riesz representation theorem together with Parseval's identity gives
\[
\|\Gamma_zQ_N\|_{\Dir^*}^2
=\sum_{n=N+1}^\infty\frac{|c_n(z)|^2}{n}.
\]

If $r=|z|$, then $|1-tz|\ge1-tr$, and therefore
\[
|c_n(z)|\le\gamma_n(r).
\]
For $z=r\in[0,1)$ equality holds simultaneously for every $n$, since $\mu$ is positive. Hence
\begin{equation}
\|\H_\mu\|_{e,\Dir\to\Z_\alpha}
=\lim_{N\to\infty}\sup_{0\le r<1}
\left(\sum_{n=N+1}^\infty\frac{\gamma_n(r)^2}{n}\right)^{1/2}.
\tag{3.8}
\end{equation}

We next convert the tail formula into a boundary formula. Put
\[
F(r):=\left(\gamma_0(r)^2+\sum_{n=1}^\infty\frac{\gamma_n(r)^2}{n}\right)^{1/2},
\qquad
F_N(r):=\left(\sum_{n=N+1}^\infty\frac{\gamma_n(r)^2}{n}\right)^{1/2}.
\]
We first show that, for each fixed $n\ge0$,
\[
\gamma_n(r)\longrightarrow0\qquad(r\to1^-).
\]
By hypothesis and Lemma 2.1,
\[
(\nu_D)_0<\infty,\qquad A_{\nu_D,\alpha}<\infty,
\]
and $\mu$ is finite because $\Psi\ge1$. Fix $0<a<1$. Since $\Psi$ is increasing on $[0,1)$, we have $\Psi(t)\ge\Psi(a)$ for $t\in[a,1)$. Also, $t^{n+2}\le t^2$ on $[0,1)$ and $d\mu=\Psi^{-1}d\nu_D$. Hence
\[
\begin{split}
\gamma_n(r)
&\le \frac{2\mu_0(1-r^2)^\alpha}{(1-a)^3}
+2(1-r^2)^\alpha\int_{[a,1)}
\frac{t^{n+2}}{(1-rt)^3}\,d\mu(t)\\
&\le \frac{2\mu_0(1-r^2)^\alpha}{(1-a)^3}
+\frac{A_{\nu_D,\alpha}}{\Psi(a)}.
\end{split}
\]
Thus
\[
\limsup_{r\to1^-}\gamma_n(r)
\le\frac{A_{\nu_D,\alpha}}{\Psi(a)}.
\]
Letting $a\to1^-$ and using $\Psi(a)\to\infty$ proves the claim.

Next fix $0<R<1$. For $0\le x<1$, let
\[
R_N(x):=\sum_{n=N+1}^\infty\frac{x^n}{n}.
\]
By Tonelli's theorem,
\[
F_N(r)^2
=4(1-r^2)^{2\alpha}\int_{[0,1)}\int_{[0,1)}
\frac{t^2s^2R_N(ts)}{(1-rt)^3(1-rs)^3}\,d\mu(t)d\mu(s).
\]
For $0\le r\le R$,
\[
F_N(r)^2
\le\frac{4}{(1-R)^6}
\int_{[0,1)}\int_{[0,1)}t^2s^2R_N(ts)\,d\mu(t)d\mu(s).
\]
Now $R_N(ts)\to0$ for every $t,s\in[0,1)$, while
\[
0\le R_N(ts)\le\log\frac{1}{1-ts}
\le\log\frac{e}{1-ts}\le\Psi(t)\Psi(s).
\]
Since $(\nu_D)_0<\infty$, dominated convergence yields
\[
\lim_{N\to\infty}\sup_{0\le r\le R}F_N(r)=0.
\]

For every fixed $N$, the preceding coefficient-wise limit implies
\[
\limsup_{r\to1^-}F(r)=\limsup_{r\to1^-}F_N(r).
\]
Hence, by (3.8),
\[
\limsup_{r\to1^-}F(r)
\le\lim_{N\to\infty}\sup_{0\le r<1}F_N(r)
=\|\H_\mu\|_{e,\Dir\to\Z_\alpha}.
\]
Conversely, for each $0<R<1$,
\[
\sup_{0\le r<1}F_N(r)
\le\max\left\{\sup_{0\le r\le R}F_N(r),\sup_{R<r<1}F(r)\right\}.
\]
Letting $N\to\infty$ and then $R\to1^-$ gives
\[
\|\H_\mu\|_{e,\Dir\to\Z_\alpha}
\le\limsup_{r\to1^-}F(r).
\]
This proves (3.6).

Finally, Tonelli's theorem and
\[
1+\sum_{n=1}^\infty\frac{(ts)^n}{n}
=\log\frac{e}{1-ts}
\]
give
\[
\begin{split}
F(r)^2
=4(1-r^2)^{2\alpha}\int_{[0,1)}\int_{[0,1)}
\frac{t^2s^2}{(1-rt)^3(1-rs)^3}
\log\frac{e}{1-ts}\,d\mu(t)d\mu(s).
\end{split}
\]
Combining this identity with (3.6) proves (3.7).
\end{proof}
\begin{remark}
The difference between (3.4) and (3.7) reflects the passage from the operator norm to the essential norm. In (3.4), the factor $Q_r(t)$ contains the zeroth-order term, the first-order term, and the second-derivative kernel. For the essential norm, the first two contributions are removed by the finite-rank operator $\Pi\H_\mu$, so only the boundary behavior of the second-derivative functionals remains. Equivalently, the intermediate formula (3.8) shows that the essential norm is determined by the high-order tail of the Dirichlet orthonormal-basis expansion.
\end{remark}
\begin{corollary}
Under the assumptions of Theorem 3.4, the operator $\H_\mu:\Dir\to\Z_\alpha$ is compact if and only if
\[
\lim_{r\to1^-}
\left(\gamma_0(r)^2+\sum_{n=1}^\infty\frac{\gamma_n(r)^2}{n}\right)^{1/2}=0.
\]
Equivalently, $\H_\mu$ is compact if and only if
\[
\lim_{r\to1^-}(1-r^2)^\alpha
\left(\int_{[0,1)}\int_{[0,1)}
\frac{t^2s^2}{(1-rt)^3(1-rs)^3}
\log\frac{e}{1-ts}\,d\mu(t)d\mu(s)\right)^{1/2}=0.
\]
\end{corollary}
\begin{proof}
A bounded operator is compact if and only if its essential norm is zero, so the conclusion follows directly from Theorem 3.4.
\end{proof}

\begin{corollary}
Under the assumptions of Theorem 3.3, if $\alpha\ge3$, then $\H_\mu:\Dir\to\Z_\alpha$ is compact.
\end{corollary}
\begin{proof}
Let
\[
F(r):=\left(\gamma_0(r)^2+\sum_{n=1}^\infty\frac{\gamma_n(r)^2}{n}\right)^{1/2}.
\]
As in the proof of Theorem 3.4, $F(r)$ is the norm in $\Dir^*$ of the functional
\[
f\mapsto2(1-r^2)^\alpha\int_{[0,1)}\frac{t^2f(t)}{(1-rt)^3}\,d\mu(t).
\]
By Lemma 2.2,
\[
F(r)\le2(1-r^2)^\alpha
\int_{[0,1)}\frac{t^2}{(1-rt)^3}\,d\nu_D(t).
\]
For $\alpha\ge3$,
\[
0\le\frac{2(1-r^2)^\alpha t^2}{(1-rt)^3}
\le16t^2\le16,
\]
and, for each fixed $t<1$, the middle expression tends to zero as $r\to1^-$. Since $\nu_D$ is finite, dominated convergence gives $F(r)\to0$. The preceding corollary now yields compactness.
\end{proof}


\subsection*{ Acknowledgements }

 This paper was supported by  National Natural Science Foundation of China (Grant No. 11671357) and Zhejiang Province Natural Science Foundation of China(Grant No. LY23A010003).

 \subsection*{ Author Contributions}
 
 The authors contributed equally to this work. All authors reviewed the manuscript.

\subsection*{ Data Availability Statement }

No datasets were generated or analysed during the current study.

\subsection*{Declarations}

\subsection*{  Competing interests }

The authors declare no competing interests.

\end{document}